\documentclass[11pt,a4paper,reqno]{amsart}
\usepackage[utf8]{inputenc}
\usepackage[T1]{fontenc}
\usepackage{xcolor, comment}

\usepackage{lmodern}
\usepackage[a4paper,left=29mm,right=29mm,top=33mm,bottom=32mm]{geometry}
\usepackage{amsmath,amssymb,amsthm}
\usepackage[hidelinks]{hyperref}

\newtheorem{theorem}{Theorem}[section]
\newtheorem{lemma}[theorem]{Lemma}
\newtheorem{proposition}[theorem]{Proposition}

\theoremstyle{definition}

\numberwithin{equation}{section}

\newcommand{\Gr}{\operatorname{Gr}}

\newcommand{\Pj}{\mathbb P}
\newcommand{\Ocal}{\mathcal O}
\newcommand{\Mcal}{\mathcal M}
\newcommand{\rk}{\operatorname{rk}}
\newcommand{\End}{\operatorname{End}}
\newcommand{\Pic}{\operatorname{Pic}}
\newcommand{\defi}[1]{\textsf{#1}}
\newcommand{\leqor}{\underset{{\scriptscriptstyle (}-{\scriptscriptstyle )}}{<}}

\newcommand{\diag}{\operatorname{diag}}
\newcommand{\Span}[1]{\langle #1\rangle}
\title[Normal bundles of canonical curves]{Stability of the normal bundle of a general canonical curve}
\author{Izzet Coskun}
\address{Department of Mathematics, Statistics, and CS \\
University of Illinois Chicago, Chicago IL 60607}
\email{icoskun@uic.edu}
\author{Rong Du}
\address{School of Mathematical Sciences, Key Laboratory of MEA (Ministry of
Education) and Shanghai Key Laboratory of PMMP, East China Normal University, Rm. 312, Math. Bldg, No. 500, Dongchuan Road, Shanghai, 200241,
P. R. China.}
\email{rdu@math.ecnu.edu.cn}
\keywords{Canonical curves, normal bundles, stability}
\subjclass[2020]{Primary: 14H60. Secondary: 14D20, 14B99.}
\begin{document}
\begin{abstract}
Let $C$ be a general canonical curve of genus $g \geq 7$ over an algebraically closed field of arbitrary characteristic. Building on the work of Coskun, Larson and Vogt, we prove that the normal bundle of $C$ is stable, settling a conjecture of Aprodu, Farkas and Ortega.
\end{abstract}
\maketitle

\section{Introduction}

Let $\Bbbk$ be an algebraically closed field of arbitrary characteristic.
Let $C$ be a general smooth projective curve of genus $g\geq7$ over
$\Bbbk$, embedded in $\Pj^{g-1}$ by the canonical linear series $|K_C|$.

Recall that the \defi{slope} of a vector bundle $V$ on a smooth projective
curve is $\mu(V)=\frac{\deg(V)}{\rk(V)}$. The bundle $V$ is \defi{(semi)stable} if
$$
\mu(W)\leqor\mu(V)
$$
for every proper nonzero subbundle $W\subset V$.
Semistable bundles enjoy good cohomological properties and, for fixed rank and degree, form irreducible moduli spaces. Furthermore, they are the building blocks of all bundles.  More precisely, every vector bundle admits a unique \defi{Harder--Narasimhan filtration} with semistable
successive quotients of strictly decreasing slopes. Every semistable bundle
admits a \defi{Jordan--H\"older filtration} with stable successive quotients
of the same slope (see \cite{HL}). Consequently, determining the stability of naturally
occurring bundles is a fundamental problem. In this paper, our main theorem is as follows.

\begin{theorem}\label{thm-main}
The normal bundle of a general canonical curve of genus $g\geq7$ over
$\Bbbk$ is stable.
\end{theorem}

Theorem \ref{thm-main} was conjectured by Aprodu, Farkas and Ortega
\cite[Conjecture 0.4]{AFO}, who proved it for curves of genus $7$ in characteristic zero. In characteristic zero,
Bruns \cite{B} proved that the normal bundle of a canonical curve of
genus $8$ is stable if and only if the curve has no $g^2_7$.
Coskun, Larson and Vogt \cite[Theorem 1.1]{CLV2} proved that the normal
bundle of a general canonical curve of genus $g\geq7$ is semistable
in arbitrary characteristic and obtained Theorem \ref{thm-main} as a corollary when $g \equiv 1, 3 \pmod{6}$. Hence, it remains to prove the theorem when $g$ is even or $g \equiv 5 \pmod{6}$.

The stability of normal bundles of Brill--Noether curves has received
considerable attention. Coskun, Larson and Vogt \cite{CLV1} and
Coskun, Jovinelly and Larson \cite{CJL} classified the stability of
normal bundles of general Brill--Noether curves in $\Pj^3$ and
$\Pj^4$, respectively. Coskun and Smith \cite{CS} proved stability
in asymptotic ranges. For results on interpolation for normal bundles,
see \cite{ALY,LV}. We refer the reader to \cite{CLV3} for a survey
of stability of naturally occurring bundles on curves and further references.

The bound $g\geq7$ is sharp. The normal bundle of a general canonical
curve of genus $4$ or $6$ is unstable and that of genus $5$ is
strictly semistable \cite{CLV2}. Moreover, the normal bundles of
trigonal or tetragonal canonical curves of genus $g\geq7$ are
unstable \cite{AFO,F1}. Hence, the generality assumption in Theorem \ref{thm-main} is necessary.

Let $B_C=N_{C/\Pj^{g-1}}\otimes K_C^{-1}$.
The defining sequence for the normal bundle and the Euler sequence imply
\begin{equation}\label{eq:slope}
\rk B_C=g-2,\qquad \det B_C\cong K_C^3,\qquad
\mu(B_C)=6+\frac{6}{g-2}.
\end{equation}
By \cite[Theorem 1.1]{CLV2}, $B_C$ is semistable. Hence, to prove Theorem \ref{thm-main}, it suffices to rule out proper
nonzero subbundles $F\subset B_C$ of the same slope.  In \S\ref{sec:genus8}, we adapt Bruns's argument for genus $8$ curves to arbitrary
characteristic. In \S\ref{sec:even-genus} and \S\ref{sec:odd}, we prove the
theorem for even $g\geq10$ and $g\equiv5\pmod6$, respectively, by specializing
to reducible canonical curves.

\subsection*{Acknowledgements}
We owe a deep intellectual debt to Eric Larson and Isabel Vogt, whose ideas have shaped our understanding of normal bundles and inspired much of this work. We would also like to thank Eric Jovinelly, Eric Riedl and Geoff Smith for invaluable discussions on normal bundles of curves.

Izzet Coskun was partially supported by the NSF grant DMS-2200684 and the Simons Foundation Travel Support for Mathematicians award SFI-MPS-TSM-00013580. Rong Du is sponsored by the National Natural Science Foundation of China (Grant
No. 12471040) and the Science and Technology Commission of Shanghai Municipality (Grant
No. 22DZ2229014).

\subsection*{AI Disclosure}
During the preparation of this manuscript, the second author used ChatGPT Astra 6.0-6.3 to discuss and refine the research idea through multiple iterative conversations and  used Codex to assist in drafting the initial manuscript. The authors subsequently reviewed, revised, and edited the AI-generated content extensively. The final version of the manuscript was produced through multiple rounds of correction and refinement by the authors, who assume full responsibility for the integrity and accuracy of the manuscript.

\section{Preliminaries}\label{sec:preliminaries}

In this section, we recall some preliminaries from \cite{CLV1} and \cite{CLV2}.
We refer the reader to \cite{ALY} for a more detailed discussion of elementary modifications.

\subsection*{Stability on nodal curves}
Let $X$ be a connected nodal curve and let $\nu:\widetilde X\to X$ be its
normalization. Let $V$ be a vector bundle on $X$ and $F\subset\nu^*V$ a
subbundle of constant rank $q>0$. For each node $p$ of $X$, let $p_1,p_2$
be its preimages in $\widetilde X$ and set
\[
\delta_p(F)=q-\dim(F_{p_1}\cap F_{p_2}),
\]
where the intersection is taken in $V_p$. Following \cite[Definition 2.1]{CLV1},
we define the \defi{adjusted slope} of $F$ by
\[
\mu_X^{\mathrm{adj}}(F)=\frac{\deg F-\sum_{p\in X_{\mathrm{sing}}}\delta_p(F)}{q},
\]
where $\deg F$ is the sum of the degrees on the components of $\widetilde X$.
We say that $V$ is \defi{(semi)stable} if $\mu_X^{\mathrm{adj}}(F)\leqor\mu(V)$
for every such $F$ with $0<q<\rk V$.

Let $\mathcal X\to\Delta$ be a proper flat family of connected nodal curves over the
spectrum of a discrete valuation ring and let $\mathcal V$ be a vector bundle
on $\mathcal X$. By \cite[Proposition 2.3(1)]{CLV1}, if the restriction of
$\mathcal V$ to the special fiber is (semi)stable, then so is its restriction
to the generic fiber.

For a nodal canonical curve $X$ of genus $g$, set $B_X:=N_{X/\Pj^{g-1}}(-1)$.
Since the relative canonical embedding in a smoothing of $X$ is a local
complete intersection, the relative twisted normal bundle restricts to
$B_X$ on the special fiber and to $B_C$ on the general fiber $C$. Hence
the (semi)stability of $B_X$ implies that of the normal bundle of a
general canonical curve of genus $g$.

\subsection*{Pointing bundles}
Let $C\subset\Pj^m$ be a smooth curve with hyperplane class $H$. Let
$\Lambda\subset\Pj^m$ be a linear space of dimension $b-1$ meeting $C$
in a divisor $A$. Assume that projection from $\Lambda$ extends to an
embedding $\pi:C\to\overline C\subset\Pj^{m-b}$. The \defi{pointing bundle}
$N_{C\to\Lambda}$ is the subbundle of $N_C$ whose fiber at $p\in C\setminus A$
is the image of $T_p\Span{p,\Lambda}$ in $N_C|_p$. By \cite[\S2.2]{CLV2},
we have the exact sequence
\[
0\to N_{C\to\Lambda}\to N_C\to\pi^*N_{\overline C}\otimes\Ocal_C(A)\to0.
\]
Since $\pi^*\Ocal_{\overline C}(1)=\Ocal_C(H-A)$, twisting by $-H$ gives
\begin{equation}\label{eq:pointing}
0\to N_{C\to\Lambda}(-H)\to N_C(-H)\to\pi^*\bigl(N_{\overline C}(-1)\bigr)\to0.
\end{equation}
By adjunction, $\det(N_C(-H))\cong K_C\otimes\Ocal_C(2H)$.
Hence the kernel of \eqref{eq:pointing} has rank $b$ and determinant $\Ocal_C(2A)$.

Recall that a \defi{positive modification} of a vector bundle $V$ at $p$ toward a line
$\ell\subset V_p$ allows a simple pole at $p$ in the direction $\ell$.
In \eqref{eq:pointing}, modifying the middle term toward $\ell$ modifies
only the kernel if $\ell$ lies in its fiber. Otherwise, it modifies only the
quotient toward the image of $\ell$ \cite[\S2.2]{CLV2}. If $X=X_1\cup X_2$ is
a nodal union of two smooth curves, then $N_X|_{X_1}$ is obtained from $N_{X_1}$
by positive modifications at the nodes toward the tangent lines of $X_2$
(see \cite{HH} and \cite[Lemma 2.4]{CLV2}).

\section{Genus eight}\label{sec:genus8}
In this section, we prove Theorem \ref{thm-main} when $g=8$ by adapting Bruns's argument in \cite[\S2.5]{B} to arbitrary characteristic.
We begin by recalling Mukai's description of general canonical curves of
genus $8$ \cite[Theorems A--C and \S3]{M}, which holds in arbitrary
characteristic. By the Brill--Noether Theorem \cite{GH,CDPR},
a general curve $C$ of genus $8$ has a $g^3_9$ and has no
$g^1_4$ or $g^2_7$. Since $C$ has no $g^2_7$, every $g^3_9$ is
very ample.
Let $C\subset\Pj^3$ be a general Brill--Noether curve of degree $9$
and genus $8$. Let $L=\mathcal{O}_C(1)$ and $M=K_C\otimes L^{-1}$. By
Riemann--Roch, we have
$$
\deg(L)=9,\quad h^0(C,L)=4,\quad
\deg(M)=5,\quad h^0(C,M)=2.
$$
Since $C$ has no $g^1_4$, the line bundle $M$ is base point free.
Mukai constructs a nonsplit extension
$$
0\to M\to E\to L\to 0
$$
in which all sections of $L$ lift to $E$. Hence, $E$ is a
globally generated rank $2$ bundle with $h^0(C,E)=6$ and
$\det E=K_C$. Let
$$
0\to S\to H^0(C,E)\otimes\mathcal{O}_C\to E\to 0
$$
be its evaluation sequence.

By Mukai's theorem, the canonical model of $C$ is a transverse
linear section of the Grassmannian $\Gr(2,6)\subset\Pj^{14}$, where the embedding of $C$ in $\Gr(2,6)$ is induced by the evaluation sequence of $E$.
Consequently,
$$
N_{C/\Pj^7}\cong N_{\Gr(2,6)/\Pj^{14}}|_C.
$$
The affine tangent space to the Pl\"ucker cone at a nonzero point of
$\bigwedge^2 W$, for a two-plane $W\subset V=H^0(C,E)^\vee$, is $W\wedge V$. Since
$$
\frac{\bigwedge^2 V}{W\wedge V}\cong\bigwedge^2(V/W),
$$
we have $N_{\Gr(2,6)/\Pj^{14}}(-1)\cong\bigwedge^2 Q$,
where $Q$ is the universal quotient bundle of rank $4$ (see also \cite{Man}).
Restricting to $C$, we obtain
$$
B_C\cong\bigwedge^2 S^\vee.
$$
Since $\det S^\vee=K_C$, exterior multiplication induces a
perfect pairing in arbitrary characteristic, yielding
\begin{equation}\label{eq:genus8-selfdual}
B_C\cong B_C^\vee\otimes K_C.
\end{equation}

Let $G^\vee$ denote the kernel of the evaluation map of $L$,
$$
0\to G^\vee\to H^0(C,L)\otimes\mathcal{O}_C\to L\to 0.
$$
Since the kernel of the evaluation map of $M$ is $M^{-1}$,
comparing the evaluation sequences of $M$, $E$ and $L$ and
dualizing, we obtain
$$
0\to G\to S^\vee\to M\to 0.
$$
Taking second exterior powers and noting that
$\bigwedge^2 G\cong G^\vee\otimes L$, we conclude that
\begin{equation}\label{eq:genus8-extension}
0\to G^\vee\otimes L\to B_C\to G\otimes M\to 0.
\end{equation}

We claim that $H^0(C,B_C\otimes M^{-1})=0$. Let $N_K$ and
$N_L$ denote the normal bundles of $C$ under the embeddings
given by $K_C$ and $L$, respectively. We have
\begin{equation}\label{eq:genus8-vanishing}
H^0(C,B_C\otimes M^{-1})
\cong H^0(C,N_K^\vee\otimes K_C\otimes L)
\cong H^0(C,N_L^\vee\otimes K_C\otimes L)=0.
\end{equation}
The first isomorphism follows from \eqref{eq:genus8-selfdual}
and the equality $K_C=L\otimes M$. For the second isomorphism,
the Euler and conormal sequences identify
$H^0(C,N_K^\vee\otimes K_C\otimes L)$ with the space of tensors
$\sum_i s_i\otimes t_i\in H^0(C,K_C)\otimes H^0(C,L)$ satisfying
$$
\sum_i s_it_i=0 \quad\mbox{and}\quad \sum_i t_i\,ds_i=0,
$$
where the differentials are computed in local trivializations.
Differentiating the first equality, we see that the second
is equivalent to $\sum_i s_i\,dt_i=0$. Hence, interchanging
the factors identifies this space with
$H^0(C,N_L^\vee\otimes K_C\otimes L)$.
This is the symmetry of the mixed Gaussian map (see \cite{W}).
Finally, by \cite[Theorem 1]{CLV1}, $N_L$ is stable of rank
$2$ and degree $50$. Since $N_L^\vee\otimes K_C\otimes L$
is stable of slope $-25+14+9=-2$, it has no nonzero global
sections.

Next, we bound the degrees of subbundles of $G$. By the
evaluation sequence of $L$, the bundle $G$ is globally generated
with $h^0(C,G)\geq4$ and $h^0(C,G^\vee)=0$.
Let $D$ be a locally free quotient of $G$ of rank $m=1$ or $2$.
Then $D$ is globally generated and $h^0(C,D^\vee)=0$.
Since $C$ is a curve, $m+1$ general global sections generate
$D$, yielding
the exact sequence
$$
0\to(\det D)^{-1}\to\mathcal{O}_C^{\oplus(m+1)}
\to D\to 0.
$$
Dualizing, we obtain $h^0(C,\det D)\geq m+1$.
Since $C$ has no $g^1_4$ or $g^2_7$, the degree of $D$ is
at least $5$ if $m=1$ and at least $8$ if $m=2$.
Since $\deg(G)=9$, every rank $1$ subsheaf of $G$ has degree
at most $1$ and every rank $2$ subsheaf of $G$ has degree
at most $4$. In particular, $G$ is stable of slope $3$.

By \cite[Theorem 1.1]{CLV2}, $B_C$ is semistable. By \eqref{eq:slope}, it has rank $6$ and slope $7$. Suppose that $B_C$ is strictly semistable.
By \eqref{eq:genus8-selfdual}, we may assume that $B_C$ has
a subbundle of slope $7$ and rank at most $3$. Indeed, if
$F'\subset B_C$ is a subbundle of slope $7$ and rank greater
than $3$, then $(B_C/F')^\vee\otimes K_C$ is a subbundle
of $B_C$ of slope $7$ and rank at most $2$.
Taking the first term of a Jordan--H\"older filtration and
tensoring by $M^{-1}$, we obtain a stable subbundle
$F\subset B_C\otimes M^{-1}$ of slope $2$ and rank at most $3$.

Tensoring \eqref{eq:genus8-extension} by $M^{-1}$, we obtain
$$
0\to G^\vee\otimes L\otimes M^{-1}
\to B_C\otimes M^{-1}\to G\to 0.
$$
Since the kernel is stable of slope $1$, the composition
$\varphi:F\hookrightarrow B_C\otimes M^{-1}\to G$ is nonzero.
By the stability of $F$, every quotient of smaller positive
rank has slope strictly greater than $2$. On the other hand,
the degree bounds on subsheaves of $G$ imply that every
rank $1$ or $2$ subsheaf has slope at most $2$. Hence,
$\varphi$ is injective and $\rk(F)=2$ or $3$.

If $\rk(F)=2$, then $\deg(F)=4$ and the degree bound implies
that $\varphi(F)$ is saturated in $G$. Hence, $G/F$ is a
line bundle of degree $5$ with at most two global sections.
If $\rk(F)=3$, then $G/F$ is a torsion sheaf of length
$9-6=3$. In either case, we conclude that
$$
h^0(C,F)\geq h^0(C,G)-h^0(C,G/F)\geq 4-3=1,
$$
contradicting \eqref{eq:genus8-vanishing}. We conclude that
$B_C$, and hence $N_{C/\Pj^7}$, is stable.

\section{Even genera}\label{sec:even-genus}
In this section, we prove Theorem \ref{thm-main} for even $g\geq 10$
by specializing to a union of an elliptic normal curve and a $g$-secant
rational normal curve in a hyperplane as in \cite{CLV2}. For background
on vector bundles on elliptic curves we refer the reader to \cite{At}.

\subsection{The specialization}\label{sec:ell}

Let $E$ be a general elliptic normal curve in $\Pj^{g-1}$ with $g$ general marked points
$p_1,\ldots,p_g$. Set $r=g-2$. Let $\Gamma=\sum p_i$ and $H=\Ocal_E(\Gamma)$.
Embed $E$ by $H$ and let
$R$ be a general rational normal curve of degree $g-2$ through the
$p_i$ in their span. Then $X=E\cup R$ is a nodal canonical curve
\cite[\S3]{CLV2}. Let $B_E=B_X|_E$ and $B_R=B_X|_R$. By
\cite[Lemma 3.1 and Theorem 4.1]{CLV2} and \cite[Lemma 5.7 and Proposition 13.7]{LV},
\begin{equation}\label{eq:restr}
\begin{gathered}
B_E\text{ is semistable of slope }3+\frac{6}{r},\\
B_R\cong\Ocal_{\Pj^1}(4)\oplus\Ocal_{\Pj^1}(3)^{r-2}\oplus\Ocal_{\Pj^1}(2).
\end{gathered}
\end{equation}
Moreover, $B_E$ is obtained from $N_E(-H)$ by positive
modifications at the $p_i$ toward $R$ \cite[Lemma 2.4]{CLV2}.

\begin{lemma}\label{lem:natural}
A class in $\Pic^d(E)$ associated rationally to $X=E\cup R$,
compatibly with isomorphisms of $X$, has the form
$$
aH+\epsilon_E,\qquad a=d/g\in\mathbb Z,
$$
where $\epsilon_E\in\Pic^0(E)$ depends only on $E$.
\end{lemma}

\begin{proof}
Fix $E$. For fixed ordered marked points, the rational normal
curves through them are parametrized by $\Mcal_{0,g}$.
Since $\Mcal_{0,g}$ is rational and $\Pic^d(E)$ contains
no rational curves, the assigned class is independent of $R$.
By symmetry in the marked points, the assignment induces
a rational map $E^{(g)}\dashrightarrow\Pic^d(E)$.
Since the fibers of the Abel--Jacobi map
$E^{(g)}\to\Pic^g(E)$ are projective spaces, this map
factors through $\Pic^g(E)$ and extends to a morphism
$\Pic^g(E)\to\Pic^d(E)$.

Choosing an origin on $E$, we identify both Picard varieties
with $E$ and express this morphism as the composition of
an endomorphism $u$ and a translation by $\epsilon_E$.
Compatibility with translations of $E$ implies that
$u\circ[g]=[d]$. If $d\neq0$, taking degrees gives
$$
\deg(u)=\frac{d^2}{g^2}.
$$
Since $\deg(u)$ is an integer, $g\mid d$. The surjectivity
of $[g]$ then implies that $u=[d/g]$.
If $d=0$, then $u=0$. In either case, the assigned class
is $aH+\epsilon_E$, where $a=d/g\in\mathbb Z$.
\end{proof}

\subsection{Excluding natural determinants}

For an elliptic normal curve of degree $d$, let $B(d,m)$ denote
the bundle obtained from $N_E(-H)$ by modifying toward a general
$d$-secant rational normal curve at all but $m$ of the points of
a general hyperplane section. In particular, $B_E=B(g,0)$.
If $D_{\mathrm{mod}}$ is the sum of the modified points, then
\begin{equation}\label{eq:degmod}
\rk B(d,m)=d-2,\qquad \det B(d,m)=2H+D_{\mathrm{mod}},
\qquad \deg B(d,m)=3(d-2)+6-m.
\end{equation}

We will specialize the rational normal curve $R$ to a tree of rational normal curves.

\begin{lemma}\label{lem:projection}
Suppose $b\geq2$, $d-m\geq b+1$ and $d\geq2b+2$.
Express the hyperplane section as $A+y+D$, where $A$ consists
of $b$ modified points and $y$ is another modified point.
Then $B(d,m)$ specializes to an extension
\begin{equation}\label{eq:projection}
0\to S\to B_0\to B(d-b,m+1)\to 0,
\end{equation}
where $S$ is stable of rank $b$ and determinant $3A+y$.
Moreover, we can fix the abstract curve $E$ and the quotient while varying $A$.
\end{lemma}

\begin{proof}
We use the first degeneration in the proof of
\cite[Lemma 4.3]{CLV2}. Given a set of points $\Gamma$,
let $\Span{\Gamma}$ denote their linear span.
Since $\Span A$ and $\Span D$ are complementary in the
hyperplane, there is a unique line $\ell$ through $y$
meeting $\Span A$ and $\Span D$ at points $x_1$ and $x_2$,
respectively. We specialize the rational curve to
$R_1\cup\ell\cup R_2$, where $R_1\subset\Span A$ and
$R_2\subset\Span D$ are general rational normal curves
through $A\cup\{x_1\}$ and $D\cup\{x_2\}$, respectively.

Projection from $\Span A$ embeds $E$ by $H-A$ and maps
$\Span D$ isomorphically onto the projected hyperplane.
The modifications at $A$ and $y$ occur in the pointing
bundle, while the remaining modifications descend to the
quotient. Hence, the pointing sequence of
\cite[\S2]{CLV2}, twisted by $-H$, yields
\eqref{eq:projection}. By \eqref{eq:degmod}, we have
$\det S=3A+y$.

To apply \cite[Lemma 4.4]{CLV2}, we need to show that $x_1$
is general in $\Span A$. Fix $H,A,y$ and vary the section
$s\in H^0(E,H(-A-y))$. Choosing a nonvanishing differential
on $E$, the residue theorem gives the unique linear relation
among the evaluation vectors at the zeros $p$ of $s$,
with coefficients $1/s'(p)$ in compatible local frames.
The partial sum over $A$ represents $x_1$.
Since $H^1(E,H-2A-y)=0$, the derivatives of $s$ at the
points of $A$ vary independently. Consequently, $x_1$
is general in $\Span A$ and \cite[Lemma 4.4]{CLV2}
implies that $S$ is stable of slope $3+1/b$.

Finally, fixing $y,D$ and the projected rational curve
fixes the quotient in \eqref{eq:projection}, since the
projected embedding is given by $H-A=y+D$.
By irreducibility, for general fixed quotient data,
$S$ is stable for general $A$.
\end{proof}

\begin{lemma}\label{lem:terminal}
The general bundle $B(d,5)$ is stable for $d\geq5$, and
$B(6,4)$ is semistable.
\end{lemma}

\begin{proof}
The first assertion is \cite[Lemma 4.5]{CLV2}, whose base
case holds in arbitrary characteristic by
\cite[Theorem 4.6]{CLV3}.

We first observe that $B(5,4)$ is stable. This bundle is a
positive elementary modification of $B(5,5)$ at a general
point $q$ toward the tangent line of a general rational
normal curve through the marked points.  Since the tangent space of the secant
hyperplane at $q$ maps isomorphically to the normal space,
$B(5,4)$ is a general positive elementary modification
of $B(5,5)$. By \cite[Proposition 4.5]{CS}, the bundle
$B(5,4)$ is semistable. Since its rank and degree are
$3$ and $11$, it is stable.

To prove the semistability of $B(6,4)$, let $p$ be a
modified point and $z$ an unmodified point. Specialize
the rational normal curve to the union of the line
$\overline{pz}$ and a general rational normal curve
through the remaining marked points meeting this line.
Projection from $z$ gives the pointing bundle sequence
\begin{equation}\label{eq:pointingline}
0\to\Ocal_E(2z+p)\to B_0\to B(5,4)\to0.
\end{equation}
Both the subbundle and the quotient are stable, and
their slopes are $3$ and $11/3$, respectively.
Since $\mu(B_0)=7/2$ and $3$ and $7/2$ are adjacent
fractions in the $2$-Farey sequence, this sequence
satisfies the hypotheses of \cite[Lemma 2.5]{CLV2}.

The family of modifications is parametrized by the
rational variety $\Mcal_{0,6}$. Since the determinant
of the subbundle in \eqref{eq:pointingline} depends on
the choice of the unmodified point $z$, by
\cite[Lemma 2.6]{CLV2}, we conclude that $B(6,4)$ is semistable.
\end{proof}

\begin{proposition}\label{prop:exclude}
Fix a general elliptic curve $E$ and $\epsilon_E\in\Pic^0(E)$. For general data, $B_E$
does not have any proper nonzero subbundles of the same slope with
determinant $aH+\epsilon_E$ for an integer $a$.
\end{proposition}

\begin{proof}
Suppose that such a subbundle has rank $f$. Comparing degrees gives
$ar=3f$. Hence, $a=1$ or $2$. Since $g$ is even and $3\mid r$,
we have $g=6k+2$ with $k\geq2$.

We first show that $B(5k+2,1)$ is semistable. Consider the
bundles $B(tk+2,6-t)$, all of slope $3+1/k$.
By Lemma \ref{lem:projection} with $b=k$, the bundle
$B(tk+2,6-t)$ specializes to an extension of
$B((t-1)k+2,7-t)$ by a stable bundle of the same slope.
By Lemma \ref{lem:terminal}, $B(k+2,5)$ is stable if
$k\geq3$ and $B(6,4)$ is semistable if $k=2$.
Hence, by induction and openness of semistability,
$B(5k+2,1)$ is semistable.

Applying Lemma \ref{lem:projection} to $B_E=B(g,0)$
with $b=k$, we obtain a specialization
$$
0\to S\to B_0\to B(5k+2,1)\to0,
$$
where $S$ is stable with $\det S=3A+y$.
Fix the quotient and vary $A$. By considering the
Jordan--H\"older factors of $B_0$, we see that the
determinant of any subbundle of $B_0$ with the same slope
has the form
$$
D_0 \quad\mbox{or}\quad 3A+y+D_0,
$$
where $D_0$ belongs to a fixed finite set of line bundles
independent of $A$. Neither expression can equal
$aH+\epsilon_E=a(A+y+D)+\epsilon_E$ for general $A$,
since $a$ and $3-a$ are nonzero and multiplication by a
nonzero integer on $E$ is finite in arbitrary characteristic.

By properness of the relative Quot scheme, the existence
of a subbundle with the same slope and prescribed determinant
is a closed condition on the semistable locus.
Indeed, the limiting quotient must be locally free,
since otherwise saturating the limiting subbundle would
contradict semistability. The proposition follows.
\end{proof}

\subsection{Simplicity and descent}\label{sec:even}

\begin{proposition}\label{prop:simple}
For general $X=E\cup R$, the bundle $B_X$ is simple. Hence,
the twisted normal bundle of a general canonical curve of
even genus $g\geq10$ is simple.
\end{proposition}

\begin{proof}
By \eqref{eq:restr}, every endomorphism of $B_X$ preserves
the maximal Harder--Narasimhan line $L=\Ocal(4)\subset B_R$.
Let
$$
\mathcal A=\ker\bigl(\End_X(B_X)\to\End_R(L)\bigr).
$$
Restriction of endomorphisms to $E$ is injective, since an
endomorphism of $B_R$ vanishing at the $g$ nodes must vanish
identically by its splitting.

Suppose $\mathcal A\neq0$ and let
$$
D=\ker(B_E\to B_E\otimes\mathcal A^\vee)
$$
be the common kernel of the restrictions of the endomorphisms
in $\mathcal A$. Since $B_E$ is semistable, the map is of
constant rank and its kernel, if nonzero, has the same slope
as $B_E$. The map is nonzero and at every node its kernel
contains the fiber of $L$. Thus $D$ is a nonzero proper
subbundle of the same slope as $B_E$.

The construction of $D$ is intrinsic and varies algebraically
on the Zariski open set where the endomorphism spaces have constant
dimension. Hence, Lemma \ref{lem:natural}
applied to its determinant contradicts Proposition
\ref{prop:exclude}. Hence $\mathcal A=0$ and the proposition
follows by semicontinuity.
\end{proof}

\begin{lemma}\label{lem:descent}
Let $Y$ be a smooth projective geometrically integral curve
over a field $K$, and $B$ a geometrically semistable bundle
on $Y$ with $\End_Y(B)=K$. If $B$ is strictly semistable over
$\overline K$, it has a proper nonzero subbundle of the same
slope defined over $K$.
\end{lemma}

\begin{proof}
Suppose $B$ is stable over $K$ but not geometrically stable.
Let $L/K$ be a finite extension, possibly inseparable, over
which $B_L$ admits a proper nonzero subbundle $F$ of the same
slope. Pushing forward under $\pi:Y_L\to Y$ and using the
projection formula, we obtain a subbundle of $B\otimes_K L$ of the same slope
$$
\pi_*F\subset \pi_*B_L\cong B\otimes_K L.
$$
In fact, $\pi$ is finite flat of degree $n=[L:K]$, so $\pi_*$ is exact and preserves local freeness.
We have $\rk(\pi_*F)=n\rk(F)$ and $\chi_K(\pi_*F)=n\chi_L(F)$.
Thus $\deg(\pi_*F)=n\deg(F)$ by Riemann--Roch. Since $B$ is simple in the category of semistable bundles
of fixed slope and $\End(B)=K$, every subbundle
of $B\otimes_K L$ with the same slope is of the form $B\otimes_K W$ for a
$K$-subspace $W\subset L$. Moreover, $\pi_*F$ is preserved
by multiplication by $L$. Hence, $W$ is a nonzero proper
ideal of $L$, which contradicts the fact that $L$ is a field.
\end{proof}

\begin{proof}[Proof of Theorem \ref{thm-main} in even genus $g\geq10$]
Suppose the theorem fails. Let $r=g-2$. By Proposition \ref{prop:simple}
and Lemma \ref{lem:descent}, $B_C$ admits a proper
nonzero subbundle $F$ of the same slope defined over
the function field of $\Mcal_g$. Set $f=\rk(F)$. Since $F$ and $B_C$ have the same slope,
we have $\deg F=6f+\frac{6f}{r}$.

The general curve $X=E\cup R$ has no automorphisms.
Since the universal curve over the automorphism-free locus
of $\overline{\Mcal}_g$ is regular, $\det F$ extends to a
line bundle $\mathcal D$ on the universal curve by taking
the closure of a divisor representing it.
By Lemma \ref{lem:natural}, the restriction of $\mathcal D$
to $E$ has the form $a_0H+\epsilon_E$.

Choose a one-parameter smoothing of $X$ with regular total
space and generic point in the locus where $F$ is defined.
Let $B$ denote the relative twisted normal bundle.
Since $E$ is a Cartier divisor on the total space with
restrictions $-\Gamma$ and $\Gamma$ to $E$ and $R$,
respectively, twisting $\mathcal D$ by a multiple of $E$,
we may assume that its special multi-degree $(d_E,d_R)$
satisfies
$$
d_E+d_R=6f+ \frac{6f}{r},\qquad
3f+2-g\leq d_R\leq3f+1,\qquad
\mathcal D|_E=aH+\epsilon_E.
$$

The inclusion $F\subset B_C$ induces a nonzero decomposable
section of $\bigwedge^f B\otimes\mathcal D^{-1}$ on the
generic fiber. After multiplying by a suitable power of
the uniformizer, this section specializes to a nonzero
section on $X$, decomposable wherever nonzero.
By \eqref{eq:restr}, the largest degree of a summand of
$\bigwedge^f B_R\otimes\mathcal D|_R^{-1}$ is
$$
3f+1-d_R\leq g-1.
$$
Consequently, the limiting section cannot vanish identically
on $E$, since otherwise its restriction to $R$ would vanish
at all $g$ nodes and hence vanish identically.

Saturating the rank $f$ subsheaf of $B_E$ determined by the
limiting section, we obtain a subbundle $G\subset B_E$ with
$\det G=\mathcal D|_E+Z$ for an effective divisor $Z$.
Since $d_R\leq3f+1$ and $B_E$ is semistable, we have
\begin{equation}\label{eq:window}
\frac{3gf}{r}-1
=3f+\frac{6f}{r}-1
\leq d_E=ag\leq\deg G\leq\frac{3gf}{r}.
\end{equation}
Consequently,
$$
0\leq 3f-ar\leq\frac{r}{g}<1.
$$
Since $3f-ar$ is an integer, we have $3f=ar$. Hence,
$d_E=\deg G$ and $Z=0$. Thus $G$ is a proper nonzero
subbundle of $B_E$ of the same slope with determinant
$aH+\epsilon_E$, contradicting Proposition \ref{prop:exclude}.
\end{proof}

\section{The case \texorpdfstring{$g\equiv5\pmod6$}{g = 5 mod 6}}\label{sec:odd}

Aprodu, Farkas and Ortega \cite{AFO} suggested studying the stability
of the normal bundle by specializing a canonical curve to the nodal union of two $(g+1)$-secant rational normal curves of degree $g-1$. Farkas and Larson \cite[\S8]{FL} used
this degeneration to prove strong stability of the restricted tangent
bundle of a very general canonical curve.
We prove Theorem \ref{thm-main} for $g\equiv5\pmod6$ by analyzing
the gluing of the twisted normal bundle at the nodes in this specialization.

Assume $g\equiv5\pmod6$ and $g\geq11$. Set $n=g+1=2s$ and
$r=g-2=n-3$. Then $3\mid s$ and $s\geq6$.

\subsection{A stability criterion}

Let $X=X_1\cup X_2$ be a general binary canonical curve consisting
of two rational normal curves of degree $n-2$ meeting at $n$ nodes
(see \cite{Ca,CCM}). For $j=1,2$, let $B_j:=B_X|_{X_j}$.
On either component, write $\Ocal(d)=\Ocal_{\Pj^1}(d)$.
We will show that both restrictions have
splitting type
\begin{equation}\label{eq:splitting}
\Ocal(4)^{\oplus 3}\oplus\Ocal(3)^{\oplus(r-3)}
\end{equation}
and that the maximal destabilizing subbundles $\Ocal(4)^{\oplus 3}$ of rank $3$ on the two curves
do not match at the nodes in the sense specified by \eqref{eq:rankone} and
\eqref{eq:ranktwo} of Proposition \ref{prop:binarycriterion}.

Write $K_1\otimes\Ocal(4)$ for the maximal destabilizing subbundle
of $B_1$ and $L_1\otimes\Ocal(3)$ for its quotient, and similarly
for $B_2$. At the $i$th node, inclusion in the common fiber followed
by projection induces a map $J_i:K_1\to L_2$ up to scalar.
For $W\subset K_1$, set $J(W)=\sum_i J_i(W)$.

\begin{proposition}\label{prop:binarycriterion}
Suppose that \eqref{eq:splitting} holds. Assume that
\begin{align}
\dim J(W)&\geq s-3 &&\mbox{if }\dim W=1,\label{eq:rankone}\\
J(W)&=L_2 &&\mbox{if }\dim W=2\label{eq:ranktwo}
\end{align}
and that the same conditions hold after interchanging $X_1$ and $X_2$.
Then $B_X$ is stable in the sense of \cite[Definition 2.1]{CLV1}.
In particular, the normal bundle of a general canonical curve of
genus $g$ is stable.
\end{proposition}

\begin{proof}
Suppose $B_X$ is not stable. Then there are subbundles
$F_1\subset B_1$ and $F_2\subset B_2$ of the same rank $0<q<r$
such that
\begin{equation}\label{eq:adjusted}
\deg F_1+\deg F_2-\sum_i\delta_i\geq q\mu(B_X)=6q+6q/r,
\end{equation}
where $\delta_i=q-\dim(F_{1,i}\cap F_{2,i})$ in the common fiber
at the $i$th node. Set $\eta_1=\deg F_1-3q$ and
$\eta_2=\deg F_2-3q$. We may assume $\eta_1\geq\eta_2$.
By \eqref{eq:splitting} and \eqref{eq:adjusted},
$$
1\leq\eta_1\leq3,\qquad
6q/r+\sum_i\delta_i\leq\eta_1+\eta_2\leq 2\eta_1.
$$

Let $W=H^0(F_1(-4))\subset K_1$ and let $V\subset L_2$ be the
span of the images of the fibers of $F_2(-3)$. Since the summands
of $F_1$ and $F_2$ have degree at most four, we have
$$
\dim W\geq\eta_1,\qquad
\dim V\leq h^0(F_2^\vee(3))=q-\eta_2.
$$
The second inequality follows by restricting linear forms on $L_2$.
Since $F_{1,i}\cap F_{2,i}$ projects into $V$, the image of
$J_i(W)$ modulo $V$ has dimension at most $\delta_i$. Hence
\begin{equation}\label{eq:rankbound}
\dim J(W)\leq q-\eta_2+\sum_i\delta_i
\leq (1-6/r)q+\eta_1<r-3,
\end{equation}
since $q<r$ and $r\geq9$. As $\dim L_2=r-3$, \eqref{eq:ranktwo}
forces $\dim W=\eta_1=1$. Hence $6q/r\leq2$ and $q\leq r/3$.
Now \eqref{eq:rankbound} gives $\dim J(W)\leq r/3-1<s-3$,
contrary to \eqref{eq:rankone}. Thus $B_X$ is stable and the result
follows by smoothing $X$ \cite[Proposition 2.3]{CLV1}.
\end{proof}

For the rest of the section, we verify \eqref{eq:splitting}, \eqref{eq:rankone} and
\eqref{eq:ranktwo} by explicit computation.

\subsection{The restrictions to the components}

Let $\alpha_i$ and $\beta_i$ be the affine coordinates of the preimages of the $i$th node on
$X_1$ and $X_2$, respectively. Set $\alpha=(\alpha_i)_i$ and $\beta=(\beta_i)_i$.
Write $\mathbf1=(1,\ldots,1)$ and let $e_i$
denote the coordinate vectors in $\Bbbk^n$. Taking residues of
dualizing differentials at the nodes gives the canonical map
of $X_1$ into $\Pj(\Bbbk^n/\Span{\mathbf1})$ (see \cite[\S2]{CCM})
$$
t\longmapsto\left[\left(\frac1{t-\alpha_j}\right)_j\right],
$$
and similarly for $X_2$. The $i$th node maps to $[e_i]$.

Set $D_1=\diag(\alpha_i)$, $P_1=\Span{\mathbf1,\alpha,\alpha^2}$ and
$U_1=\Bbbk^n/P_1$, where products are coordinatewise.
Multiplying the $j$th coordinate by $(t-\alpha_j)^2$ and projecting
to $U_1$ induces an isomorphism
$$
N_{X_1/\Pj^{n-2}}\otimes\Ocal(2-n)\cong U_1\otimes\Ocal(2).
$$
Indeed, the map kills $\mathbf1$, the position vector and its
derivative, and is surjective even at the marked points and infinity.
In these coordinates the tangent directions of $X_2$ at the nodes
are the classes of the columns $u_i$ of the alternating matrix
$M_1$ given by
\begin{equation}\label{eq:matrix}
u_i(j)=\frac{(\alpha_i-\alpha_j)^2}{\beta_i-\beta_j}\quad(j\neq i),\qquad u_i(i)=0.
\end{equation}
Thus $B_1$ is obtained from $U_1\otimes\Ocal(2)$ by positive
modifications in the directions $[u_i]$ at $\alpha_i$
\cite[Lemma 2.4]{CLV2}. Interchanging $\alpha$ and $\beta$ gives the corresponding
matrices $D_2,M_2$ and spaces $P_2,U_2$ on $X_2$.

We now identify the spaces in Proposition \ref{prop:binarycriterion}. Set
\begin{equation}\label{eq:KLA}
K_j=M_j^{-1}P_j,\qquad L_j=\Bbbk^n/(K_j+D_jK_j),\qquad j=1,2.
\end{equation}
Assume that $M_j$ is invertible and $\dim(K_j+D_jK_j)=6$ for $j=1,2$,
as we verify in \S\ref{sec:cycles}.
In homogeneous coordinates $t=T/S$, the sections
$[u_i]/(t-\alpha_i)$ of $B_1(-3)$ give the resolution
\begin{equation}\label{eq:res}
0\to K_1\otimes\Ocal(-1)\xrightarrow{\,TI-SD_1\,}
\Bbbk^n\otimes\Ocal\to B_1(-3)\to0.
\end{equation}
Indeed, the sections generate $B_1(-3)$ away from the marked points since $M_1$
is invertible. At $\alpha_i$ the pole of the $i$th section generates
the modification direction and the others generate the quotient.
For $v\in K_1$, the vector $(tI-D_1)v$ gives the relation
$\sum_i v_i[u_i]=0$ in $U_1$. These relations are fiberwise
independent since $e_i\notin K_1$ by transversality.

Identifying $D_1K_1$ with $K_1$, the map into
$K_1\oplus D_1K_1$ is $v\mapsto(Tv,-Sv)$. Its cokernel is
$K_1\otimes\Ocal(1)$ via $(v,w)\mapsto Sv+Tw$.
Splitting off a constant complement proves \eqref{eq:splitting}
for $B_1$. In particular, on $S=1$ the constant
vector $v\in K_1\subset\Bbbk^n$ represents $v$ in the maximal
destabilizing subbundle.

\subsection{The gluing maps}\label{sec:gluing}

Let $s_{\nu j}$ be the section of $B_\nu(-3)$ corresponding to $e_j$
in \eqref{eq:res} on $X_\nu$, for $\nu=1,2$. We trivialize $\Ocal(-3)$
on $S=1$. Fix a node $p_i=[e_i]$ and set
$$
A_j=\alpha_i-\alpha_j,\qquad C_j=\beta_i-\beta_j,\qquad
C=\diag(C_j)=\beta_i I-D_2.
$$

We first show that $s_{1i}(\alpha_i)=s_{2i}(\beta_i)$ in $B_X|_{p_i}$.
Near the origin, consider the map
$$
\Phi(Z,W)=-\sum_{j\ne i}\frac{e_j}{1+Z/A_j+W/C_j}
\quad\mbox{with values in } V=\Bbbk^n/\Span{\mathbf1}.
$$
Since $\sum_j e_j=0$, we have
$$\Phi(Z,0)=e_i+\sum_{j\ne i}\frac{Ze_j}{A_j+Z}.$$
Thus $\Phi$ lifts the two parameterizations along the axes, with
$t=\alpha_i+Z$ and $t'=\beta_i+W$, and $\Phi(0,0)=e_i$.

On the punctured $Z$-axis, $\xi=Z^{-1}\partial_W\Phi(Z,0)$
represents $s_{1i}$. Indeed, in the above lift,
$$
\xi_i=0,\qquad (A_j+Z)^2\xi_j=\frac{A_j^2}{ZC_j}=\frac{u_i(j)}Z
\qquad(j\ne i).
$$
For any homogeneous equation $F$ of $X$, $F(\Phi)$ vanishes on both
axes. Write $F(\Phi)=ZWG$ with $G$ regular at the origin.
In the frame $\Phi(Z,0)$, the conormal class of $F$ pairs with $s_{1i}$ to give
$$
dF_{\Phi(Z,0)}(\xi)=\frac1Z\left.\partial_W(F(\Phi))\right|_{W=0}
=G(Z,0).
$$
Similarly, the pairing on $X_2$ is $G(0,W)$. Both specialize to
$G(0,0)$ in the same frame. Since these classes generate the
conormal fiber, the two vectors agree.

For $v\in K_1$, set $d_i=0$, $d_j=v_j/A_j$ for $j\ne i$ and
$R=M_1d$. Choose $q_i$ arbitrarily and set
\begin{equation}\label{eq:Y}
q_j=\frac{R_j-R_i}{A_j},\qquad Y_j=\frac{q_j-q_i}{A_j}
\quad(j\ne i),\qquad Y_i=0.
\end{equation}
The Euler map $V\to B_X|_{p_i}$ factors through $U_1$ and $U_2$
on the respective branches. On $X_1$, $[M_1e_j]$ maps to
$A_js_{1j}(\alpha_i)$, including $j=i$ since the modification
kills $[M_1e_i]$. Similarly, $[M_2e_j]$ maps to $C_js_{2j}(\beta_i)$.

The images of $Y$ in $U_1$ and $U_2$ are $[R]$ and $[C^2Y]$,
respectively, since $A_j^2Y_j=R_j-R_i-q_iA_j$ for all $j$.
Thus $\sum_{j\ne i}v_js_{1j}(\alpha_i)$ has coefficient vector
$CM_2^{-1}C^2Y$ on $X_2$. Adding the common $i$th term and projecting
to $L_2$ gives
\begin{equation}\label{eq:node}
J_i(v)=\bigl[v_ie_i+CM_2^{-1}C^2Y\bigr].
\end{equation}
Changing $q_i$ adds a multiple of $M_2e_i$ to $C^2Y$, leaving
\eqref{eq:node} unchanged since $Ce_i=0$.

\subsection{Specializing the marked points}\label{sec:cycles}

Let $\Lambda$ be the union of $s/3$ general fibers of $t\mapsto t^3+t$.
Since $3t^2+1\not\equiv0$ in every characteristic, each chosen fiber
consists of three distinct points $a,b,c$ satisfying
\begin{equation}\label{eq:triple}
(t-a)(t-b)=t^2+ct+c^2+1.
\end{equation}
Index the nodes by ordered pairs $(a,b)$ of distinct points in the
same fiber, with third point $c$. Over $\Bbbk[[\varepsilon]]$, set
\begin{equation}\label{eq:collision}
\alpha_{(a,b)}=a+\varepsilon b,\qquad
\beta_{(a,b)}=b+\varepsilon a.
\end{equation}
The marked points are distinct on the generic fiber. By \eqref{eq:matrix},
$N_\nu=\varepsilon M_\nu$ is regular at zero with reduction
\begin{equation}\label{eq:leading}
(\overline N_1w)_{(a,b)}=(c-a)w_{(c,b)},\qquad
(\overline N_2w)_{(a,b)}=(c-b)w_{(a,c)}.
\end{equation}
Indeed, in row $(a,b)$ of $M_1$ only column $(c,b)$ has a pole,
and similarly for $M_2$. Both reductions are invertible.

Identify $K_1$ with the polynomials $P$ of degree at most two by
$v=N_1^{-1}P(\alpha)$ and rescale the target by $T=\diag_{(a,b)}(b-c)$. Since
$(T\overline N_2^{-1}w)_{(a,b)}=w_{(a,c)}$, the vectors
$TN_2^{-1}U(\beta)+D_2TN_2^{-1}V(\beta)$ spanning $T(K_2+D_2K_2)$
specialize to
\begin{equation}\label{eq:limitQ}
\mathcal Q=\{(U(c)+bV(c))_{(a,b)}:\deg U,\deg V\leq2\}.
\end{equation}
For each $c\in\Lambda$, the entries in the pair $(a,b),(b,a)$ are
\begin{equation}\label{eq:polys}
\bigl(U(c)+bV(c),\ U(c)+aV(c)\bigr).
\end{equation}
They determine $U(c),V(c)$ since $a\ne b$. By interpolation,
projection onto any three pairs identifies $\mathcal Q$ with
$\Bbbk^6$. Hence the quotient is free with special fiber
$\Bbbk^n/\mathcal Q$. By symmetry, $\dim(K_\nu+D_\nu K_\nu)=6$
for $\nu=1,2$ on the generic fiber. Hence, for general points, $M_j$ is invertible and $K_j + D_j K_j$ has dimension 6 for $j=1,2$. This concludes the proof of  \eqref{eq:splitting}.

\begin{lemma}\label{lem:columns}
For $i=(x,y)$ with third point $z$, the map
$P\mapsto\varepsilon T J_i(N_1^{-1}P(\alpha))$ extends over zero
and specializes to
\begin{equation}\label{eq:columns}
P\longmapsto\frac{y-z}{y-x}
\bigl[P(x)e_{(x,y)}+P(y)e_{(y,x)}\bigr]
\quad\mbox{in }\Bbbk^n/\mathcal Q.
\end{equation}
\end{lemma}

\begin{proof}
Set $v=N_1^{-1}P(\alpha)$ and $h=(x,z)$. Among the $A_j$ with $j\ne i$, only
$A_h=\varepsilon(y-z)$ vanishes at zero. Choose $q_i=q_h$
in \eqref{eq:Y}, so $Y_i=Y_h=0$.

Only $d_h$ can have a pole, and $\varepsilon d_h=v_h/(y-z)$.
Since $N_1v=P(\alpha)$, \eqref{eq:leading} gives
$$
\overline{\varepsilon^2R}=\overline N_1\,\overline{\varepsilon d}
=\frac{P(y)}{y-z}e_{(y,z)}.
$$
In rows $i,h$ of $\varepsilon R=N_1d$, the term involving $d_h$
vanishes at zero since $(N_1)_{ih}=-\varepsilon^3(y-z)$ and
$(N_1)_{hh}=0$. The surviving columns $(z,y)$ and $(y,z)$ give
$$
\overline{\varepsilon R_i}=\frac{P(x)}{x-z},\qquad
\overline{\varepsilon R_h}=\frac{P(x)}{x-y}.
$$
Since $\varepsilon^2q_i=\varepsilon^2q_h=
(\varepsilon R_h-\varepsilon R_i)/(y-z)$, \eqref{eq:Y} gives
$$
\rho:=\overline{\varepsilon^2q}
=\frac{P(x)(e_i+e_h)}{(x-y)(x-z)}
+\frac{P(y)e_{(y,z)}}{(x-y)(y-z)}.
$$

Thus $\varepsilon^2Y$ is regular since $Y_i=Y_h=0$ and the other
$A_j$ are units. By \eqref{eq:node} and $M_2^{-1}=\varepsilon N_2^{-1}$,
$$
\varepsilon T J_i(v)=
\bigl[\varepsilon v_iTe_i+CTN_2^{-1}C^2(\varepsilon^2Y)\bigr].
$$
By \eqref{eq:leading}, the limiting representative has entry
\begin{equation}\label{eq:T}
(y-b)(y-c)^2\overline{\varepsilon^2Y}_{(a,c)}
=(z-a)(y-c)\bigl(\rho_{(a,c)}-\rho_i\bigr)
\end{equation}
in row $(a,b)$. Indeed, $A_jY_j=q_j-q_i$ for all $j$, and
\eqref{eq:triple} gives
$(y-b)(y-c)=a^2+ay+y^2+1=(x-a)(z-a)$.
Since $(z-a)(y-c)=(z+b+c)(y-c)$, the term $-\rho_i(z-a)(y-c)$
belongs to $\mathcal Q$ by \eqref{eq:limitQ}. Modulo $\mathcal Q$,
only rows $(x,y)$ and $(y,x)$ remain, with entries
$(z-x)(y-z)\rho_h$ and $(z-y)(y-z)\rho_{(y,z)}$, respectively.
Substituting $\rho$ gives \eqref{eq:columns}.
\end{proof}

\subsection{The rank bounds}

\begin{proposition}\label{prop:rank}
For general marked points, \eqref{eq:rankone} and
\eqref{eq:ranktwo} hold for both components.
\end{proposition}

\begin{proof}
Since $\dim L_2=2(s-3)$, both assertions amount to
$$
\dim J(W)\geq m(s-3)\qquad\mbox{for }m=\dim W\in\{1,2\}.
$$
By Lemma \ref{lem:columns}, before passing to the quotient, the
limiting images span the direct sum over $c\in\Lambda$ of the images
of $W\to\Bbbk^2$, $P\mapsto(P(a),P(b))$.

The rank of this evaluation map drops below $m$ precisely when $W$ contains
$(t-a)(t-b)=t^2+ct+c^2+1$. Any three of these quadratics are
independent by the Vandermonde determinant. Hence, we may omit three
pairs containing all those where the rank drops. The remaining
pairs contribute a space of dimension $m(s-3)$ meeting $\mathcal Q$
trivially, since projection onto the omitted pairs is injective on
$\mathcal Q$ by \eqref{eq:polys}.

Rescaling preserves the rank on the generic fiber.
Failure of the bound is a closed rank condition on the relative
Grassmannian of $m$-planes, hence has closed image in the base by
properness. The bound therefore holds for all $W$ on the generic
fiber and hence for general marked points. Exchanging $(a,b)$ and
$(b,a)$ in \eqref{eq:collision} interchanges the components.
\end{proof}

Propositions \ref{prop:binarycriterion} and \ref{prop:rank}
complete the proof of Theorem \ref{thm-main} for $g\equiv5\pmod6$.

\end{document}